\documentclass[12pt,a4paper]{article}
\usepackage[T1]{fontenc}
\usepackage{lmodern}
\usepackage[margin=25mm,headheight=27pt]{geometry}
\usepackage{amsmath,amssymb,amsthm,mathtools,bm,mathrsfs}
\usepackage{booktabs,longtable,array,enumitem,microtype}
\usepackage[dvipsnames]{xcolor}
\usepackage{sectsty,needspace}
\allsectionsfont{\raggedright}
\usepackage{hyperref,fancyhdr}
\hypersetup{colorlinks=true,linkcolor=blue,citecolor=blue,urlcolor=blue,
 pdftitle={Regularity of vertex operator algebras and their fixed-point subalgebras},pdfauthor={Jiancai Sun and Ruochen Yang}}
\renewcommand{\refname}{References}
\newtheorem{theorem}{Theorem}[section]
\newtheorem{proposition}[theorem]{Proposition}
\newtheorem{lemma}[theorem]{Lemma}
\newtheorem{corollary}[theorem]{Corollary}
\theoremstyle{definition}\newtheorem{definition}[theorem]{Definition}
\newtheorem{example}[theorem]{Example}
\theoremstyle{remark}\newtheorem{remark}[theorem]{Remark}

\newcommand{\C}{\mathbb C}
\newcommand{\Z}{\mathbb Z}
\newcommand{\N}{\mathbb Z_{\geq0}}
\newcommand{\one}{\mathbf1}
\newcommand{\wt}{\operatorname{wt}}

\newcommand{\Span}{\operatorname{span}_{\C}}
\newcommand{\id}{\operatorname{id}}
\newcommand{\End}{\operatorname{End}}
\newcommand{\Aut}{\operatorname{Aut}}
\newcommand{\Sol}{\mathcal S}
\numberwithin{equation}{section}
\setlist{itemsep=3pt,topsep=5pt}
\setlist[enumerate]{label=(\arabic*)}
\begin{document}
\begin{center}
{\Large\bfseries Regularity of vertex operator algebras\\[3pt]
and their fixed-point subalgebras\par}
\end{center}
\vspace{6pt}
\begingroup
\renewcommand{\thefootnote}{}
\endgroup
\begin{center}
Jiancai Sun\\
Department of Mathematics and Newtouch Center for Mathematics\\
Shanghai University, Shanghai 200444, China\\
E-mail address: \href{mailto:jcsun@shu.edu.cn}{jcsun@shu.edu.cn}
\end{center}
\vspace{0pt}
\begin{center}
Ruochen Yang\\
Department of Mathematics\\
Shanghai University, Shanghai 200444, China\\
E-mail address: \href{mailto:yangruochen@shu.edu.cn}{yangruochen@shu.edu.cn}
\end{center}
\thispagestyle{plain}
\begin{abstract}
Let $(V,Y,\one,\omega)$ be a simple vertex operator algebra of CFT type, and let $G$ be a finite subgroup of $\Aut(V,\omega)$. We prove, without assuming that $V$ is self-contragredient, that $V$ is regular if and only if the fixed-point subalgebra $V^G$ is regular. In particular, the fixed-point subalgebra of a regular vertex operator algebra of CFT type under any finite group of automorphisms is regular.
\end{abstract}
\par

\section{Introduction}\label{sec:intro}
A fundamental question in the representation theory of vertex operator algebras is whether modules are completely reducible \cite{Zhu,DLMreg,DLMtw}.
The notion of rationality first appeared in \cite{Zhu}; we use the definition in \cite{DLMreg}, where a vertex operator algebra $V$ is called rational if every admissible $V$-module is completely reducible.
Regularity, also introduced in \cite{DLMreg}, is a stronger condition: every weak $V$-module is a direct sum of irreducible ordinary $V$-modules.
Closely related to these two notions is $C_2$-cofiniteness, a finiteness condition that goes back to \cite{Zhu}: for vertex operator algebras of CFT type, regularity is equivalent to rationality together with $C_2$-cofiniteness \cite{Li,ABD}.

Orbifold constructions and twisted sectors originated in the physics literature on conformal field theory \cite{DHVW,DVVV}.
Mathematically, if $V$ is a vertex operator algebra and $G$ is a finite subgroup of $\Aut(V,\omega)$, then the fixed-point subalgebra $V^G$ is again a vertex operator algebra, called an orbifold \cite{FLM,DMg,DLMmod}.
Orbifold theory studies how the structure and representations of $V^G$ are determined by $V$ and its twisted modules \cite{DLMtw,DRXorb,McRtw}.

A central problem of this theory is the orbifold conjecture: if $V$ is rational (regular), then $V^G$ is also rational (regular) for every finite subgroup $G$ of $\Aut(V,\omega)$.
The conjecture arose from the study of rational conformal field theory \cite{MS,DVVV}; it was formulated explicitly for vertex operator algebras in \cite{Yamauchi}, and \cite{Abe} divided it into two problems, one on rationality and one on $C_2$-cofiniteness.
For $C_2$-cofiniteness, \cite{Miy} proved that if $V$ is a simple $C_2$-cofinite vertex operator algebra of CFT type and $G$ is a finite solvable group, then $V^G$ is $C_2$-cofinite; \cite{Riesen} extended this result to arbitrary finite groups.
For regularity, \cite{CM} proved that if $V$ is a simple, self-contragredient, regular vertex operator algebra of CFT type and $G$ is a finite solvable group, then $V^G$ is regular.
Using \cite{McRtw}, \cite{Riesen} further showed that if $V$ is strongly rational (that is, simple, of CFT type, self-contragredient, rational, and $C_2$-cofinite), then $V^G$ is strongly rational for every finite group $G$.
In the opposite direction, \cite{DH} proved that if $V$ is simple, $G$ is a finite solvable group, and $V^G$ is rational, then $V$ is $g$-rational for every $g\in G$, and in particular $V$ is rational.
Without assuming solvability, \cite{McRcpt} showed that if $V$ is a simple vertex operator algebra of CFT type and $V^G$ is strongly rational for a finite group $G$, then $V$ is also strongly rational.
The above results on regularity and rationality require either that $V$ (or $V^G$) be self-contragredient or that $G$ be a finite solvable group.
However, self-contragredience depends on the choice of conformal vector and does not follow from regularity; for instance, the shifted lattice vertex operator algebra of \cite{DMshift} (Example~\ref{ex:shifted}) is regular but not self-contragredient.
In this paper, without assuming self-contragredience, we settle the regularity part of the conjecture for vertex operator algebras of CFT type and arbitrary finite groups, and also prove its converse; this is our main theorem.

\begin{theorem}\label{thm:main}
Let $(V,Y,\one,\omega)$ be a simple vertex operator algebra of CFT type, and let $G$ be a finite subgroup of $\Aut(V,\omega)$. Then
\[
 (V,Y,\one,\omega)\ \text{is regular}\quad\Longleftrightarrow\quad(V^G,Y,\one,\omega)\ \text{is regular}.
\]
\end{theorem}

Since a regular vertex operator algebra of CFT type is simple, the forward direction of Theorem~\ref{thm:main} shows that, for a regular vertex operator algebra $(V,Y,\one,\omega)$ of CFT type, the fixed-point subalgebra under any finite subgroup of $\Aut(V,\omega)$ is again regular (Corollary~\ref{cor:regular-down}).

The proof of Theorem~\ref{thm:main} is based on the conformal weight one equation.
For $V$ of CFT type, we define a bilinear form $B$ and a linear form $l$ on $V_1$ by $x_1y=B(x,y)\one$ and $L(1)x=l(x)\one$, $x,y\in V_1$, and consider the system of linear equations $2B(h,x)=l(x)$, $x\in V_1$, in the unknown $h\in V_1$ (Definition~\ref{def:weightone}).
By \cite{WY}, this system has a solution when $V$ is a simple regular vertex operator algebra of CFT type (Proposition~\ref{prop:existence}).
Inspired by \cite{WY}, we determine the spectrum of $h_0$ for every solution $h$, using only that $V$ is simple and of CFT type, and prove that $\omega^h=\omega+L(-1)h$ makes $V^{\sigma_h}$ a simple self-contragredient vertex operator algebra of CFT type, where $\sigma_h=e^{2\pi\mathrm ih_0}$ (Theorem~\ref{thm:weightone}).

When the equation has a solution, it also has one fixed by $G$, since the set of solutions is a $G$-stable affine subspace of $V_1$ (Lemma~\ref{lem:average}); for such $h$, $\sigma_h$ commutes with every element of $G$.
The key idea is to study the subalgebra $(V^{\sigma_h})^G=(V^G)^{\sigma_h}$ of common fixed points of $G$ and $\sigma_h$ with respect to the conformal vector $\omega^h$, and then to return to $\omega$, since regularity is unaffected by a change of conformal vector \cite{Lconf}.
For the forward direction, \cite{McRrat} and \cite{Riesen} give, in turn, the strong rationality of $(V^{\sigma_h},\omega^h)$ and of $((V^{\sigma_h})^G,\omega^h)$; since $(V^{\sigma_h})^G$ is also the fixed-point subalgebra of $V^G$ under the cyclic group $\langle\sigma_h\rangle$ of order at most $2$, \cite{Abe2,DH} yield the regularity of $V^G$.
For the reverse direction, we take a solution $h$ for $V^G$; by Lemma~\ref{lem:average}, it is a solution for $V$ fixed by $G$.
Then \cite{McRrat} gives the strong rationality of $((V^G)^{\sigma_h},\omega^h)$.
Since Theorem~\ref{thm:weightone} does not require the regularity of $V$, the vertex operator algebra $(V^{\sigma_h},\omega^h)$ is still simple and of CFT type, so \cite{McRcpt} gives its strong rationality; applying \cite{Abe2,DH} to $\langle\sigma_h\rangle$ then yields the regularity of $V$.

The paper is organized as follows.
In Section~\ref{sec:prelim}, we recall basic notions and results on vertex operator algebras, fixed-point subalgebras, regularity, and strong rationality.
Section~\ref{sec:weightone} is devoted to the conformal weight one equation: for any solution $h$, we determine the spectrum of $h_0$ and prove that $\omega^h$ makes $V^{\sigma_h}$ a simple self-contragredient vertex operator algebra of CFT type (Theorem~\ref{thm:weightone}).
In Section~\ref{sec:proofs}, we prove the main theorem, Theorem~\ref{thm:main}; that is, for a simple vertex operator algebra $V$ of CFT type and a finite subgroup $G$ of $\Aut(V,\omega)$, $V$ is regular if and only if $V^G$ is regular.

\medskip\noindent\textbf{Acknowledgment.}
J.-C. Sun acknowledges support from the National Natural Science Foundation of China (Nos.~12071276, 11931009, and 12226402) and the Science and Technology Commission of Shanghai Municipality (No.~25ZR1401126).

\section{Preliminaries}\label{sec:prelim}
In this section, we recall the basic definitions and results needed later and fix our notation.
In Section~\ref{subsec:voa}, we review vertex operator algebras following \cite{FHL,Kac,LL}, introduce conformal vectors of a vertex algebra, and set up our conventions for automorphisms and fixed-point subalgebras.
Section~\ref{subsec:modules} is devoted to rationality, regularity, and $C_2$-cofiniteness \cite{Zhu,DLMreg,ABD}: we record how these notions are related, note that regularity is unaffected by a change of conformal vector, and show that $C_2$-cofiniteness and regularity pass upward along fixed-point subalgebras.
Section~\ref{subsec:forms} begins with the contragredient module of \cite{FHL} and the notion of self-contragredience, which leads to strong rationality, and ends with the orbifold results for strongly rational vertex operator algebras.

\Needspace{3\baselineskip}
\subsection{Vertex operator algebras, automorphisms, and fixed-point subalgebras}\label{subsec:voa}
All vector spaces in this paper are over $\C$. We first recall, following \cite{FHL,Kac,LL}, the definition of a vertex operator algebra and its basic properties.

\begin{definition}\label{def:voa}
A \emph{vertex operator algebra} is a quadruple $(V,Y,\one,\omega)$, where $V$ is a $\Z$-graded vector space such that
\[
 V=\bigoplus_{n\in\Z}V_n,\qquad \dim V_n<\infty,\qquad V_n=0\quad\text{for $n$ sufficiently small};
\]
$Y$ is a linear map
\[
 \begin{aligned}
 Y(\cdot,z):V&\longrightarrow(\End V)[[z,z^{-1}]],\\
 a&\longmapsto Y(a,z)=\sum_{n\in\Z}a_nz^{-n-1};
 \end{aligned}
\]
$\one\in V_0$ is called the \emph{vacuum vector}, and $\omega\in V_2$ is called the \emph{conformal vector}. These data are subject to the following conditions.
\begin{enumerate}
\item For any $a,b\in V$, one has $a_nb=0$ for $n$ sufficiently large.
\item The vacuum property and the creation property hold:
\[
 Y(\one,z)=\id_V,\qquad Y(a,z)\one\in V[[z]],\qquad \left.Y(a,z)\one\right|_{z=0}=a,\quad a\in V.
\]
\item For any $a,b\in V$, the Jacobi identity holds:
\begin{equation*}
 \begin{aligned}
 &z_0^{-1}\delta\!\left(\frac{z_1-z_2}{z_0}\right)Y(a,z_1)Y(b,z_2)
 -z_0^{-1}\delta\!\left(\frac{z_2-z_1}{-z_0}\right)Y(b,z_2)Y(a,z_1)\\
 &\hspace{12mm}=z_2^{-1}\delta\!\left(\frac{z_1-z_0}{z_2}\right)Y(Y(a,z_0)b,z_2),
 \end{aligned}
\end{equation*}
where $\delta(z)=\sum_{n\in\Z}z^n$ and each binomial expression is expanded in nonnegative integral powers of its second variable.
\item Write
\[
 Y(\omega,z)=\sum_{n\in\Z}L(n)z^{-n-2},\qquad L(n)=\omega_{n+1}.
\]
There exists $c\in\C$ such that
\[
 [L(m),L(n)]=(m-n)L(m+n)+\frac{m^3-m}{12}\delta_{m+n,0}\,c\,\id_V,\qquad m,n\in\Z;
\]
the number $c$ is called the \emph{central charge} of $V$. Moreover, $L(0)a=na$ for $n\in\Z$ and $a\in V_n$, and
\[
 Y(L(-1)a,z)=\frac{d}{dz}Y(a,z),\qquad a\in V.
\]
\end{enumerate}
For a nonzero $a\in V_n$, the integer $n$ is called the \emph{conformal weight} of $a$, and we write $\wt a=n$.
\end{definition}

A triple $(V,Y,\one)$ subject only to conditions (1)--(3) of Definition~\ref{def:voa} is called a \emph{vertex algebra} \cite[Definition~3.1.1]{LL}.
By forgetting the grading and the conformal vector, one obtains from every vertex operator algebra its \emph{underlying vertex algebra}.
For a vertex algebra $V$, the operator $D\in\End V$ defined by $Da=a_{-2}\one$ for $a\in V$ is called the \emph{translation operator} of $V$;
when $V$ is a vertex operator algebra, $D=L(-1)$.
Now let $V$ be a vertex operator algebra. For homogeneous $a,b\in V$ and $n\in\Z$ with $a_nb\ne0$, we have
\begin{equation}\label{eq:weights}
 \wt(a_nb)=\wt a+\wt b-n-1 .
\end{equation}

The conformal vector in Definition~\ref{def:voa} is part of the data of a vertex operator algebra.
In this paper, however, we need to compare different conformal vectors on the same vertex algebra, so we introduce this notion separately, following \cite[Definition~4.10]{Kac} and \cite[Section~3]{Bor}.
We adopt the form of \cite[Section~4, (4.1), (4.2)]{Lconf} and require the eigenvalues of $L'(0)$ to be integers.

\begin{definition}\label{def:conformal-vector}
Let $(V,Y,\one)$ be a vertex algebra, let $\omega'\in V$, and write $Y(\omega',z)=\sum_{n\in\Z}L'(n)z^{-n-2}$. We call $\omega'$ a \emph{conformal vector} of $V$ if there exists $c'\in\C$ such that
\[
 [L'(m),L'(n)]=(m-n)L'(m+n)+\frac{m^3-m}{12}\delta_{m+n,0}\,c'\,\id_V,\qquad m,n\in\Z,
\]
and if $L'(-1)=D$, $L'(0)$ is diagonalizable on $V$ with integral eigenvalues, and $L'(n)$ is locally nilpotent on $V$ for every $n\in\Z_{>0}$.
\end{definition}

\Needspace{5\baselineskip}
The relation between conformal vectors and vertex operator algebras is as follows; see \cite[Section~4]{Lconf}.

\begin{remark}\label{rem:cv-voa}
\begin{enumerate}
\item If $(V,Y,\one,\omega)$ is a vertex operator algebra, then $\omega$ is a conformal vector of $V$.
\item Conversely, let $\omega'$ be a conformal vector of a vertex algebra $(V,Y,\one)$, and set
\[
 V_{(n)}=\{a\in V:L'(0)a=na\},\qquad n\in\Z .
\]
If $\dim V_{(n)}<\infty$ for every $n\in\Z$ and $V_{(n)}=0$ for $n$ sufficiently small, then $(V,Y,\one,\omega')$ is a vertex operator algebra with grading $V=\bigoplus_{n\in\Z}V_{(n)}$.
\item Whenever the conformal vector needs to be emphasized, we denote a vertex operator algebra $V$ with conformal vector $\omega$ by $(V,\omega)$.
\end{enumerate}
\end{remark}

For the notion of CFT type, we follow the convention of \cite[Section~2]{ABD}.

\begin{definition}\label{def:cft}
A vertex operator algebra $V$ is said to be of \emph{CFT type} if
\[
 V_0=\C\one\ne0,\qquad V_n=0,\quad n\in\Z_{<0}.
\]
\end{definition}

By Definition~\ref{def:cft}, being of CFT type depends on the choice of conformal vector, since the grading of $V$ is determined by $L(0)$.

For ideals and simplicity, we use \cite[Definition~3.9.7, Remark~3.9.8]{LL}.

\begin{definition}\label{def:ideal-simple}
An \emph{ideal} of a vertex algebra $V$ is a subspace $I\subseteq V$ such that
\[
 DI\subseteq I,\qquad a_nI\subseteq I,\quad a\in V,\ n\in\Z.
\]
We say that $V$ is \emph{simple} if $V\ne0$ and its only ideals are $0$ and $V$.
\end{definition}

By Definition~\ref{def:ideal-simple}, simplicity depends only on the underlying vertex algebra and not on the choice of conformal vector.

Next, we recall automorphisms as in \cite[Section~3.9]{LL}.

\begin{definition}\label{def:automorphism}
Let $(V,Y,\one,\omega)$ be a vertex operator algebra. An \emph{automorphism} of $(V,\omega)$ is a linear isomorphism $g\colon V\to V$ such that
\[
 g\one=\one,\qquad g\omega=\omega,\qquad g(a_nb)=(ga)_n(gb),\quad a,b\in V,\ n\in\Z.
\]
The automorphisms of $(V,\omega)$ form a group under composition, denoted by $\Aut(V,\omega)$.
\end{definition}

For a subgroup of $\Aut(V,\omega)$, we consider its fixed-point subalgebra; this notion originates in orbifold theory \cite{DVVV}, and its mathematical study can be found in \cite{DMg}.

\begin{definition}\label{def:fixed}
Let $(V,Y,\one,\omega)$ be a vertex operator algebra, and let $G$ be a subgroup of $\Aut(V,\omega)$. Set
\[
 V^G=\{a\in V:ga=a,\ g\in G\}.
\]
For $g\in\Aut(V,\omega)$, we write $V^g=V^{\langle g\rangle}$.
\end{definition}

Since every $g\in\Aut(V,\omega)$ fixes $\omega$, it commutes with all $L(n)$ and hence preserves each $V_n$.
Therefore
\[
 V^G=\bigoplus_{n\in\Z}(V^G)_n,\qquad (V^G)_n=V_n\cap V^G .
\]
By Definition~\ref{def:automorphism}, $V^G$ also contains $\one$ and $\omega$, and $a_mb\in V^G$ for $a,b\in V^G$ and $m\in\Z$.
Hence $(V^G,Y,\one,\omega)$ is a vertex operator algebra, called the \emph{fixed-point subalgebra} of $V$; if $(V,\omega)$ is of CFT type, then $(V^G,\omega)$ is also of CFT type.
As for simplicity, the following result is proved in \cite[Theorem~4.4]{DMg}.

\begin{proposition}\label{prop:dlm}
Let $V$ be a simple vertex operator algebra, and let $G$ be a finite subgroup of $\Aut(V,\omega)$. Then $V^G$ is simple.
\end{proposition}

\Needspace{3\baselineskip}
\subsection{Rationality, regularity, and \texorpdfstring{$C_2$}{C2}-cofiniteness}\label{subsec:modules}
This subsection treats rationality, regularity, and $C_2$-cofiniteness, their behavior under a change of conformal vector, and the passage of the last two from $V^G$ to $V$.
Throughout this subsection, we fix a vertex operator algebra $(V,Y,\one,\omega)$. We use the definition of a weak $V$-module in \cite{DLMreg,ABD}.

\begin{definition}\label{def:weak}
A \emph{weak $V$-module} is a vector space $M$ together with a linear map
\[
 \begin{aligned}
 Y_M(\cdot,z):V&\longrightarrow(\End M)[[z,z^{-1}]],\\
 a&\longmapsto Y_M(a,z)=\sum_{n\in\Z}a_nz^{-n-1},
 \end{aligned}
\]
such that, for any $a,b\in V$ and $w\in M$,
\[
 a_nw=0\quad\text{for $n$ sufficiently large},\qquad Y_M(\one,z)=\id_M,
\]
and the Jacobi identity
\[
 \begin{aligned}
 &z_0^{-1}\delta\!\left(\frac{z_1-z_2}{z_0}\right)Y_M(a,z_1)Y_M(b,z_2)
 -z_0^{-1}\delta\!\left(\frac{z_2-z_1}{-z_0}\right)Y_M(b,z_2)Y_M(a,z_1)\\
 &\hspace{12mm}=z_2^{-1}\delta\!\left(\frac{z_1-z_0}{z_2}\right)Y_M(Y(a,z_0)b,z_2)
 \end{aligned}
\]
holds.
\end{definition}

Write $Y_M(\omega,z)=\sum_{n\in\Z}L_M(n)z^{-n-2}$.
We now recall the definitions of admissible and ordinary modules \cite{DLMreg,Li,ABD}.

\begin{definition}\label{def:admissible}
Let $M$ be a weak $V$-module.
\begin{enumerate}
\item We say that $M$ is \emph{admissible} if $M$ has a grading
\[
 M=\bigoplus_{n\in\N}M(n),\qquad a_mM(n)\subseteq M(n+\wt a-m-1),
\]
where the second condition is required for all homogeneous $a\in V$, $m\in\Z$, and $n\in\N$, with the convention that components of negative degree are zero.
\item We say that $M$ is \emph{ordinary} if
\[
 M=\bigoplus_{\lambda\in\C}M_\lambda,\qquad L_M(0)|_{M_\lambda}=\lambda\,\id_{M_\lambda},\qquad \dim M_\lambda<\infty,
\]
and, for each $\lambda\in\C$, $M_{\lambda+n}=0$ for all sufficiently small integers $n$.
\end{enumerate}
\end{definition}

Complete reducibility of these two classes of modules leads to the following definitions \cite{Zhu,DLMreg,ABD}.

\begin{definition}\label{def:rational}
We say that $V$ is \emph{rational} if every admissible $V$-module is a direct sum of irreducible admissible $V$-modules.
We say that $V$ is \emph{regular} if every weak $V$-module is a direct sum of irreducible ordinary $V$-modules.
\end{definition}

Under the assumption of CFT type, rationality implies simplicity; see \cite[Lemma~2.1]{DRX}.

\begin{lemma}\label{lem:simple}
A rational vertex operator algebra of CFT type is simple.
\end{lemma}

We next recall $C_2$-cofiniteness, a notion introduced in \cite[Section~4.4]{Zhu}.

\begin{definition}\label{def:C2}
Let
\[
 C_2(V)=\Span\{a_{-2}b:a,b\in V\}.
\]
We say that $V$ is \emph{$C_2$-cofinite} if $\dim V/C_2(V)<\infty$.
\end{definition}

By definition, $C_2$-cofiniteness does not depend on the choice of conformal vector.
The following result relates regularity to rationality and $C_2$-cofiniteness, and shows that regularity is preserved under a change of conformal vector;
for (1), see \cite[Theorem~3.8]{Li} and \cite[Theorem~4.5]{ABD}, and for (2), see \cite[Theorem~4.4]{Lconf}.

\begin{proposition}\label{prop:c2}
\begin{enumerate}
\item Let $V$ be a vertex operator algebra of CFT type. Then $V$ is regular if and only if $V$ is rational and $C_2$-cofinite.
\item Let $(V,Y,\one,\omega)$ be a regular vertex operator algebra, and let $\omega'$ be a conformal vector of $V$.
Then $(V,Y,\one,\omega')$ is a vertex operator algebra, and it is regular.
\end{enumerate}
\end{proposition}

Finally, we turn to fixed-point subalgebras: both $C_2$-cofiniteness and regularity pass upward along them.

\begin{lemma}\label{lem:solvable-up}
Let $V$ be a vertex operator algebra of CFT type, and let $G$ be a subgroup of $\Aut(V,\omega)$. Then the following hold.
\begin{enumerate}
\item If $V^G$ is $C_2$-cofinite, then $V$ is also $C_2$-cofinite.
\item If $V$ is simple, $G$ is finite and solvable, and $V^G$ is regular, then $V$ is regular.
\end{enumerate}
\end{lemma}
\begin{proof}
(1) Since $\omega\in V^G$, the fixed-point subalgebra $V^G$ is a vertex operator subalgebra of $V$ with the same conformal vector; the assertion therefore follows from \cite[Proposition~5.1~(2)]{Abe2}.
(2) Since $V^G$ is regular, Proposition~\ref{prop:c2}~(1) shows that $V^G$ is rational and $C_2$-cofinite.
Taking $g=\id_V$ in \cite[Theorem~4.1]{DH}, we see that $V$ is rational; moreover, $V$ is $C_2$-cofinite by (1).
Hence $V$ is regular by Proposition~\ref{prop:c2}~(1).
\end{proof}

\Needspace{3\baselineskip}
\subsection{Self-contragredience, strong rationality, and finite orbifolds}\label{subsec:forms}
In this subsection, we recall contragredient modules and self-contragredience, and collect, for later use, the orbifold results for strongly rational vertex operator algebras.
We begin with the contragredient module, following \cite[Section~5.2]{FHL}.

\begin{definition}\label{def:selfdual}
Let $(V,Y,\one,\omega)$ be a vertex operator algebra, let $V'=\bigoplus_{n\in\Z}V_n^*$, and denote by $\langle\ ,\ \rangle$ the natural pairing between $V'$ and $V$. By \cite[Theorem~5.2.1]{FHL}, the formula
\[
 \langle Y_{V'}(a,z)\varphi,b\rangle=\bigl\langle \varphi,Y\bigl(e^{zL(1)}(-z^{-2})^{L(0)}a,z^{-1}\bigr)b\bigr\rangle,\qquad a,b\in V,\ \varphi\in V',
\]
endows $V'$ with the structure of an ordinary $V$-module; this module is called the \emph{contragredient module} of $V$.
We say that $V$ is \emph{self-contragredient} if $V$ is isomorphic to $V'$ as a $V$-module.
\end{definition}

Combining \cite[Remark~5.3.3]{FHL} with \cite[Theorem~3.1, Corollary~3.2]{LiForm}, one obtains the following criterion for simple vertex operator algebras of CFT type.

\begin{proposition}\label{prop:selfdual}
Let $V$ be a simple vertex operator algebra of CFT type. Then $V$ is self-contragredient if and only if $L(1)V_1=0$.
\end{proposition}

Self-contragredience depends on the conformal vector and is not implied by regularity, as the following example shows.

\begin{example}\label{ex:shifted}
Let $L=\Z\alpha$ be a positive-definite even lattice of rank one with $(\alpha,\alpha)=2N$, where $N\ge2$,
and let $(V_L,\omega_L)$ be the corresponding lattice vertex operator algebra \cite{DLMreg,LL}.
Fix an integer $k$ with $0<k<N$, and set $\eta=\frac{k}{2N}\alpha$.
By \cite[Section~5, Example~1~(ii)]{DMshift}, $(V_L,\omega_L+\eta(-2)\one)$ is a simple regular vertex operator algebra of CFT type;
since $2\eta\notin L$, it is not self-contragredient by \cite[Theorem~4.4]{DMshift}.
\end{example}

The notion of strong rationality \cite{DMeff,McRtw} adds self-contragredience to simplicity, CFT type, rationality, and $C_2$-cofiniteness.

\begin{definition}\label{def:strong}
A vertex operator algebra $V$ is said to be \emph{strongly rational} if $V$ is simple, of CFT type, self-contragredient, rational, and $C_2$-cofinite.
\end{definition}

For fixed-point subalgebras under finite groups, strong rationality is preserved in both directions:
part (1) below is due to \cite[Theorem~1.4]{Riesen}, and part (2) to \cite[Theorem~4.14]{McRcpt}.

\begin{proposition}\label{prop:orbifold}
Let $V$ be a vertex operator algebra, and let $G$ be a finite subgroup of $\Aut(V,\omega)$. Then the following hold.
\begin{enumerate}
\item If $V$ is strongly rational, then $V^G$ is strongly rational.
\item If $V$ is a simple vertex operator algebra of CFT type and $V^G$ is strongly rational, then $V$ is strongly rational.
\end{enumerate}
\end{proposition}

\Needspace{4\baselineskip}
The last result of this subsection is the case of \cite[Theorem~5.18]{McRrat} that we need; it gives the strong rationality of a fixed-point subalgebra with respect to another conformal vector.

\begin{proposition}\label{prop:mcrae}
Let $(V,Y,\one,\omega)$ be a simple regular vertex operator algebra of CFT type, and let $g\in\Aut(V,\omega)$ be of finite order.
Let $v\in V^g$ satisfy $v_0\omega=0$, and set $\widetilde\omega=\omega+v_{-2}\one$.
If $(V^g,Y,\one,\widetilde\omega)$ is a self-contragredient vertex operator algebra of CFT type, then $(V^g,Y,\one,\widetilde\omega)$ is strongly rational.
\end{proposition}
\begin{proof}
By Proposition~\ref{prop:c2}~(1), $V$ is rational and $C_2$-cofinite, so the Zhu algebra of $(V,\omega)$ is semisimple by \cite[Theorem~2.2.3]{Zhu}.
Taking the trivial group $G=\{\id_V\}$ and the adjoint module $M=V$ in \cite[Theorem~3~(ii), (1.14)]{DLMmod}, we obtain the modular identity required in \cite[Assumption~5.5]{McRrat}.
Hence \cite[Assumptions~5.5, 5.11, Theorem~5.18]{McRrat} yield the assertion.
\end{proof}

\section{The conformal weight one equation and fixed-point subalgebras}\label{sec:weightone}
In this section, we study the conformal weight one equation of a vertex operator algebra of CFT type, together with the fixed-point subalgebras determined by its solutions.
Section~\ref{subsec:weightone-data} introduces this equation, proves that it has solutions for simple regular vertex operator algebras of CFT type, and examines the action of finite groups on the set of solutions.
For each solution $h$, we then introduce the candidate $\omega+L(-1)h$ for a new conformal vector, prove that $h_0$ is a derivation, and establish several relations between $h_0$ and $L(1)-2h_1$.
Section~\ref{subsec:spectrum} is concerned with a simple vertex operator algebra $V$ of CFT type and a solution $h$ of its conformal weight one equation.
Setting $\sigma_h=e^{2\pi\mathrm ih_0}$, we determine the spectrum of $h_0$ and the grading given by $\omega+L(-1)h$, show that this vector makes $V^{\sigma_h}$ a simple self-contragredient vertex operator algebra of CFT type, and prove that this vertex operator algebra is strongly rational in the regular case.

\Needspace{3\baselineskip}
\subsection{The conformal weight one equation and its solutions}\label{subsec:weightone-data}
This subsection introduces the conformal weight one equation, shows that it is solvable for simple regular vertex operator algebras of CFT type, and describes how finite groups act on its solutions.
Each solution $h$ determines the vector $\omega+L(-1)h$, a candidate for a new conformal vector; we recall this construction, prove that $h_0$ is a derivation, and establish several relations between $h_0$ and $L^h(1)$.

In a vertex operator algebra $V$ of CFT type, it follows from \eqref{eq:weights} that $x_1y$ and $L(1)x$ lie in $V_0=\C\one$ for vectors $x,y$ of conformal weight one; this leads to the following definition.

\begin{definition}\label{def:weightone}
Let $(V,Y,\one,\omega)$ be a vertex operator algebra of CFT type. Define a bilinear form $B$ and a linear form $l$ on $V_1$ by
\[
 x_1y=B(x,y)\one,\qquad L(1)x=l(x)\one,\qquad x,y\in V_1 .
\]
We call the system of linear equations in $h\in V_1$
\begin{equation}\label{eq:weightone}
 2B(h,x)=l(x),\qquad x\in V_1,
\end{equation}
the \emph{conformal weight one equation} of $V$, and denote its set of solutions by $\Sol(V)$.
\end{definition}

For a vertex operator algebra $(V,Y,\one,\omega)$ of CFT type, let $\one'\in V'$ be the vector such that $\langle\one',\one\rangle=1$ and $\langle\one',V_n\rangle=0$ for all $n\in\Z_{>0}$.
The existence of solutions of the conformal weight one equation follows from \cite[Proposition~6.6]{WY}.

\begin{proposition}\label{prop:existence}
Let $V$ be a simple regular vertex operator algebra of CFT type. Then $\Sol(V)\ne\varnothing$.
\end{proposition}
\begin{proof}
By Proposition~\ref{prop:c2}~(1), $V$ is rational and $C_2$-cofinite. Taking the trivial group $G=\{\id_V\}$ and the adjoint module $M=V$ in \cite[Theorem~3~(ii), (1.14)]{DLMmod}, we obtain the modular identity required in \cite[Proposition~6.6]{WY}.
Since $V$ is of CFT type, its lowest conformal weight space is $V_0=\C\one$, so the linear functional $f$ in \cite[Section~6.1]{WY} is exactly $\one'$.
Hence \cite[Proposition~6.6]{WY} yields a vector $h\in V_1$ such that
\[
 2\langle\one',h_1x\rangle=\langle\one',L(1)x\rangle,\qquad x\in V_1 .
\]
By Definition~\ref{def:weightone}, this is precisely \eqref{eq:weightone}, so $h\in\Sol(V)$.
\end{proof}

We now turn to the action of finite groups on the set of solutions. Let $(V,Y,\one,\omega)$ be a vertex operator algebra of CFT type, and let $G$ be a finite subgroup of $\Aut(V,\omega)$. Since $(V^G)_n=V_n\cap V^G,\ n\in\Z$, we have $(V^G)_1=(V_1)^G$, and $V^G$ is also of CFT type;
therefore the bilinear form and the linear form defined for $V^G$ by Definition~\ref{def:weightone} are precisely the restrictions of $B$ and $l$ to $(V_1)^G$.

\begin{lemma}\label{lem:average}
Let $(V,Y,\one,\omega)$ be a vertex operator algebra of CFT type, and let $G$ be a finite subgroup of $\Aut(V,\omega)$. Then the following hold.
\begin{enumerate}
\item If $\Sol(V)\ne\varnothing$, then $\Sol(V)$ is a $G$-stable affine subspace of $V_1$, and $\Sol(V)\cap(V_1)^G\ne\varnothing$.
\item $\Sol(V^G)=\Sol(V)\cap(V_1)^G$.
\end{enumerate}
\end{lemma}
\begin{proof}
Let $g\in G$. Since $g$ preserves $V_1$, fixes $\one$, commutes with $L(1)$, and satisfies $g(x_1y)=(gx)_1(gy)$, we obtain
\[
 B(gx,gy)=B(x,y),\qquad l(gx)=l(x),\qquad x,y\in V_1 .
\]
(1) Let $h\in\Sol(V)$. For $x\in V_1$, the above invariance gives
\[
 2B(gh,x)=2B(h,g^{-1}x)=l(g^{-1}x)=l(x),
\]
so $gh\in\Sol(V)$; that is, $\Sol(V)$ is $G$-stable.
As the nonempty set of solutions of the system of linear equations \eqref{eq:weightone}, $\Sol(V)$ is an affine subspace;
hence $\frac1{|G|}\sum_{g\in G}gh\in\Sol(V)$, and this vector is fixed by $G$, so it lies in $(V_1)^G$.
(2) By Definition~\ref{def:weightone}, $\Sol(V^G)$ consists of those $h\in(V_1)^G$ that satisfy $2B(h,y)=l(y)$ for all $y\in(V_1)^G$.
If $h\in\Sol(V)\cap(V_1)^G$, then $2B(h,x)=l(x)$ holds for all $x\in V_1$, in particular for all $x\in(V_1)^G$, so $h\in\Sol(V^G)$.
Conversely, let $h\in\Sol(V^G)$. For $g\in G$ and $x\in V_1$, the equality $gh=h$ and the above invariance give $B(h,gx)=B(gh,gx)=B(h,x)$ and $l(gx)=l(x)$.
Averaging over $g$ and noting that $\frac1{|G|}\sum_{g\in G}gx\in(V_1)^G$, we obtain
\[
 2B(h,x)=2B\Bigl(h,\tfrac1{|G|}\textstyle\sum_{g\in G}gx\Bigr)=l\Bigl(\tfrac1{|G|}\textstyle\sum_{g\in G}gx\Bigr)=l(x),\qquad x\in V_1,
\]
where the second equality follows from $h\in\Sol(V^G)$. Hence $h\in\Sol(V)$.
\end{proof}

A solution of the conformal weight one equation gives a candidate for a new conformal vector; this construction can be found in \cite{DMshift,LM}.

\begin{definition}\label{def:shift}
Let $(V,Y,\one,\omega)$ be a vertex operator algebra of CFT type, and let $h\in V_1$. Set $\omega^h=\omega+L(-1)h$, and write
\[
 Y(\omega^h,z)=\sum_{n\in\Z}L^h(n)z^{-n-2}.
\]
\end{definition}

By Definition~\ref{def:voa}~(4), we have $(L(-1)h)_{n+1}=-(n+1)h_n,\ n\in\Z$, and hence
\begin{equation}\label{eq:shift}
 L^h(n)=L(n)-(n+1)h_n,\qquad n\in\Z;
\end{equation}
in particular, $L^h(-1)=L(-1)$, $L^h(0)=L(0)-h_0$, and $L^h(1)=L(1)-2h_1$.
By \cite[Proposition~4.1]{LM}, the operators $L^h(n)$, $n\in\Z$, satisfy the Virasoro relations of Definition~\ref{def:conformal-vector};
moreover, for $n\in\Z_{>0}$, we have $L^h(n)V_m\subseteq V_{m-n},\ m\in\Z$, so $L^h(n)$ is locally nilpotent on $V$.
Thus $\omega^h$ satisfies all the conditions of Definition~\ref{def:conformal-vector} except the requirement that $L^h(0)$ be diagonalizable on $V$ with integral eigenvalues.

Finally, we recall the notion of a derivation \cite{Bor86,DLMcpt}. Let $(V,Y,\one,\omega)$ be a vertex operator algebra. A linear map $d\colon V\to V$ is called a \emph{derivation} of $(V,\omega)$ if $d$ preserves each $V_n$ and satisfies $d\one=0$, $d\omega=0$, and
\[
 [d,a_m]=(da)_m,\qquad a\in V,\ m\in\Z.
\]
For a solution $h$ of the conformal weight one equation, the following lemma collects basic properties of $h_0$ and $L^h(1)$.

\begin{lemma}\label{lem:relations}
Let $(V,Y,\one,\omega)$ be a vertex operator algebra of CFT type, and let $h\in\Sol(V)$. Then the following hold.
\begin{enumerate}
\item $h_0h=0$, and $h_0$ is a derivation of $(V,\omega)$.
\item $[h_0,L^h(1)]=0$ and $[L^h(0),L^h(1)]=-L^h(1)$.
\item For $n\in\Z$, $L^h(1)V_n\subseteq V_{n-1}$; moreover, $L^h(1)V_1=0$.
\item For $u\in V$, $\langle\one',L^h(1)u\rangle=0$.
\end{enumerate}
\end{lemma}
\begin{proof}
(1) By \eqref{eq:weights}, $h_1h\in\C\one$ and $h_jh=0,\ j\in\Z_{\ge2}$.
Applying skew symmetry $Y(a,z)b=e^{zL(-1)}Y(b,-z)a$ \cite[Proposition~3.1.19]{LL} with $a=b=h$, and noting that $L(-1)\one=0$ \cite[(3.1.26)]{LL}, we get
\[
 h_0h=-h_0h+L(-1)(h_1h)=-h_0h,
\]
so $h_0h=0$.
Expanding in the same way with $a=h$ and $b=\omega$, and using $\omega_0h=L(-1)h$, $\omega_1h=h$, $\omega_2h=L(1)h\in\C\one$, and $\omega_jh=0,\ j\in\Z_{\ge3}$, we obtain
\[
 h_0\omega=-\omega_0h+L(-1)(\omega_1h)-\tfrac12L(-1)^2(\omega_2h)=-L(-1)h+L(-1)h-\tfrac12L(-1)^2L(1)h=0 .
\]
In addition, $h_0$ preserves each $V_n$ (by \eqref{eq:weights}), $h_0\one=0$ (by Definition~\ref{def:voa}~(2)), and the commutator formula \cite[(3.1.9)]{LL} gives $[h_0,a_m]=(h_0a)_m,\ a\in V,\ m\in\Z$. Therefore $h_0$ is a derivation of $(V,\omega)$.
(2) Taking $a=\omega$ and $a=h$ in turn in $[h_0,a_m]=(h_0a)_m$ and using $h_0\omega=h_0h=0$, we see that $h_0$ commutes with $L^h(1)=\omega_2-2h_1$; the relation $[L^h(0),L^h(1)]=-L^h(1)$ is a special case of the Virasoro relations.
(3) By \eqref{eq:weights}, $L^h(1)V_n\subseteq V_{n-1},\ n\in\Z$. For $x\in V_1$, combining \eqref{eq:shift} with Definition~\ref{def:weightone} and using $h\in\Sol(V)$, we obtain
\[
 L^h(1)x=L(1)x-2h_1x=\bigl(l(x)-2B(h,x)\bigr)\one=0 .
\]
(4) The functional $\langle\one',\cdot\rangle$ depends only on the component of conformal weight zero of its argument. By (3), the component of $L^h(1)u$ of conformal weight zero is the image under $L^h(1)$ of the component of $u$ of conformal weight one, and hence vanishes; thus $\langle\one',L^h(1)u\rangle=0$.
\end{proof}

\Needspace{3\baselineskip}
\subsection{The spectrum of \texorpdfstring{$h_0$}{h\_0} and the fixed-point subalgebra \texorpdfstring{$V^{\sigma_h}$}{V\textasciicircum\unichar{"03C3}\_h}}\label{subsec:spectrum}
This subsection is devoted to the operators $h_0$ and $L^h(0)$ determined by a solution $h$ of the conformal weight one equation of a simple vertex operator algebra $V$ of CFT type. Using formal monodromy and the matrix coefficient $\Theta$ associated with $h$, we determine the spectra of these two operators and deduce that, for $\sigma_h=e^{2\pi\mathrm ih_0}$, the vector $\omega^h$ makes the fixed-point subalgebra $V^{\sigma_h}$ a simple self-contragredient vertex operator algebra of CFT type (Theorem~\ref{thm:weightone}). If $V$ is moreover regular, then $(V^{\sigma_h},\omega^h)$ is strongly rational.

We begin with a nondegeneracy property, which follows directly from \cite[proof of Lemma~6.3]{WY}.

\begin{lemma}\label{lem:nonvanishing}
Let $(V,Y,\one,\omega)$ be a simple vertex operator algebra of CFT type, and let $y\in V$ be nonzero. Then there exists a homogeneous vector $w\in V$ such that $\langle\one',Y(y,z)w\rangle\ne0$.
\end{lemma}

Following \cite[Definition~6.14 and the proof of Proposition~6.18, step~(i)]{WY}, we introduce the matrix coefficient $\Theta$ determined by a solution of the conformal weight one equation.

\begin{definition}\label{def:matrix-coefficient}
Let $(V,Y,\one,\omega)$ be a vertex operator algebra of CFT type, and let $h\in\Sol(V)$. For $\alpha\in\C$, we regard $z^\alpha$ and $\log z$ as formal symbols obeying the usual differentiation rules $\frac{d}{dz}z^\alpha=\alpha z^{\alpha-1}$ and $\frac{d}{dz}\log z=z^{-1}$.
By Lemma~\ref{lem:relations}~(1), $L^h(0)=L(0)-h_0$ preserves each $V_n$. For $n\in\Z$ and $\lambda\in\C$, define, on the generalized $\lambda$-eigenspace of $L^h(0)$ in $V_n$,
\[
 z^{-2L^h(0)}=z^{-2\lambda}\exp\bigl(-2(L^h(0)-\lambda\id_V)\log z\bigr),\qquad e^{\pi\mathrm iL^h(0)}=e^{\pi\mathrm i\lambda}\exp\bigl(\pi\mathrm i(L^h(0)-\lambda\id_V)\bigr),
\]
where $L^h(0)-\lambda\id_V$ is nilpotent on this subspace, so that both exponential series are finite sums. Since $V_n$ is finite-dimensional, it is the direct sum of these generalized eigenspaces; therefore the above formulas define $z^{-2L^h(0)}$ and $e^{\pi\mathrm iL^h(0)}$ on each $V_n$, and hence on $V$. For $n,j\in\Z$, $v\in V_n$, and $w\in V_j$, set
\begin{equation}\label{eq:matrix-coefficient}
 \mathcal C(z)=e^{zL^h(1)}e^{\pi\mathrm iL^h(0)}z^{-2L^h(0)},\qquad
 \Theta(v,w;z)=\bigl\langle\one',Y\bigl(\mathcal C(z)v,z^{-1}\bigr)w\bigr\rangle,
\end{equation}
and extend $\Theta(v,w;z)$ bilinearly to all $v,w\in V$.
\end{definition}

We now establish the basic properties of $\Theta$.

\begin{lemma}\label{lem:ode}
Let $(V,Y,\one,\omega)$ be a vertex operator algebra of CFT type, let $h\in\Sol(V)$, and let $\Theta$ be as in Definition~\ref{def:matrix-coefficient}. Then, for $n,j\in\Z$, $v\in V_n$, and $w\in V_j$, the following hold.
\begin{enumerate}
\item For $p\in\Z$ and $u\in V_p$, we have
\begin{equation}\label{eq:coefficient}
 \langle\one',Y(u,z)w\rangle=\langle\one',u_{p+j-1}w\rangle z^{-p-j};
\end{equation}
moreover, $\Theta(v,w;z)$ is a finite sum of terms of the form $c\,z^\alpha(\log z)^k$ with $c,\alpha\in\C$ and $k\in\N$.
\item We have
\begin{equation}\label{eq:ode}
 \frac{d}{dz}\Theta(v,w;z)=\Theta\bigl(v,L^h(1)w;z\bigr).
\end{equation}
\item $\Theta(v,w;z)$ is zero if $j<0$, and is a polynomial in $z$ of degree at most $j$ if $j\ge0$.
\item If $m\in\Z$, $q\in\C$, and $y\in V_m$ satisfy $L^h(1)y=0$ and $h_0y=qy$, then
\begin{equation}\label{eq:monomial}
 \Theta(y,w;z)=e^{\pi\mathrm i(m-q)}\langle\one',y_{m+j-1}w\rangle\, z^{\,j-m+2q}.
\end{equation}
\end{enumerate}
\end{lemma}
\begin{proof}
(1) Let $p\in\Z$ and $u\in V_p$. By \eqref{eq:weights}, we have $u_iw\in V_{p+j-i-1}$ for all $i\in\Z$, and the definition of $\one'$ gives $\langle\one',V_i\rangle=0$ for all $i\ne0$. Hence, in $\langle\one',Y(u,z)w\rangle=\sum_{i\in\Z}\langle\one',u_iw\rangle z^{-i-1}$, only the term with $i=p+j-1$ can be nonzero, which proves \eqref{eq:coefficient}.
To prove the second assertion, note that Lemma~\ref{lem:relations}~(3) gives $L^h(1)V_i\subseteq V_{i-1}$ for all $i\in\Z$. Since $V_{-1}=0$, the operator $e^{zL^h(1)}$ is given on $V_n$ by a finite sum; the operators $z^{-2L^h(0)}$ and $e^{\pi\mathrm iL^h(0)}$ of Definition~\ref{def:matrix-coefficient} are also given by finite sums.
Thus $\mathcal C(z)v$ is a finite sum of terms of the form $c\,z^\alpha(\log z)^ku$ with $c,\alpha\in\C$, $k\in\N$, and $u$ homogeneous; applying \eqref{eq:coefficient} and \eqref{eq:matrix-coefficient} to each term completes the proof of (1).
(2) Differentiating $\mathcal C(z)$ by means of the relation $[L^h(0),L^h(1)]=-L^h(1)$ of Lemma~\ref{lem:relations}~(2) and following the computation in \cite[proof of Proposition~6.18, step~(ii)]{WY}, we obtain
\[
 \frac{d}{dz}\Theta(v,w;z)
 =-\bigl\langle\one',[L^h(1),Y(\mathcal C(z)v,z^{-1})]w\bigr\rangle
 =\Theta\bigl(v,L^h(1)w;z\bigr),
\]
where the last equality follows from Lemma~\ref{lem:relations}~(4).
(3) Since $V$ is of CFT type, we have $w\in V_j=0$ if $j<0$, in which case $\Theta(v,w;z)=0$. Now let $j\ge0$. By Lemma~\ref{lem:relations}~(3), we have $L^h(1)^{j+1}w\in V_{-1}=0$, so repeated application of (2) gives $\frac{d^{j+1}}{dz^{j+1}}\Theta(v,w;z)=0$. Since a finite sum of the form in (1) has zero derivative if and only if it is constant, it follows inductively that $\Theta(v,w;z)$ is a polynomial in $z$ of degree at most $j$.
(4) Since $h_0y=qy$ and $L^h(0)=L(0)-h_0$, we have $L^h(0)y=(m-q)y$, so $z^{-2L^h(0)}y=z^{-2(m-q)}y$ and $e^{\pi\mathrm iL^h(0)}y=e^{\pi\mathrm i(m-q)}y$; moreover, $L^h(1)y=0$ gives $e^{zL^h(1)}y=y$. Hence $\mathcal C(z)y=e^{\pi\mathrm i(m-q)}z^{-2(m-q)}y$. Substituting this into \eqref{eq:matrix-coefficient} and applying \eqref{eq:coefficient} to $u=y$, we obtain \eqref{eq:monomial}.
\end{proof}

The following theorem determines the spectra of $h_0$ and $L^h(0)$ and describes the structure of the fixed-point subalgebra $V^{\sigma_h}$.

\begin{theorem}\label{thm:weightone}
Let $(V,Y,\one,\omega)$ be a simple vertex operator algebra of CFT type, let $h\in\Sol(V)$, and set $\sigma_h=e^{2\pi\mathrm i h_0}$. Then the following hold.
\begin{enumerate}
\item The operator $h_0$ is diagonalizable on $V$ with eigenvalues in $\frac12\Z$; moreover, for $n\in\Z_{>0}$, $q\in\frac12\Z$, and nonzero $v\in V_n$ with $h_0v=qv$, we have $n-2q\ge1$.
\item The operator $L^h(0)$ is diagonalizable on $V$ with eigenvalues in $\frac12\N$ and finite-dimensional eigenspaces, and
\[
 \ker L^h(0)=\C\one,\qquad \ker\bigl(L^h(0)-\id_V\bigr)=V_1\cap\ker h_0,\qquad L^h(1)\ker\bigl(L^h(0)-\id_V\bigr)=0 .
\]
\item The operator $\sigma_h$ belongs to $\Aut(V,\omega)$ and satisfies $\sigma_h^2=\id_V$; moreover, $(V^{\sigma_h},Y,\one,\omega^h)$ is a simple self-contragredient vertex operator algebra of CFT type.
\item If $G$ is a subgroup of $\Aut(V,\omega)$ with $h\in(V_1)^G$, then $\sigma_h$ commutes with every element of $G$, and $G$ fixes $\omega^h$.
\end{enumerate}
\end{theorem}

\begin{proof}
(1) We first determine the spectrum of $h_0$. Following \cite[proof of Proposition~6.18, step~(iv)]{WY}, we define the formal monodromy operator $\mathcal M$ as the linear operator on finite sums of the form in Lemma~\ref{lem:ode}~(1) given by
\[
 \mathcal M\bigl(z^\alpha(\log z)^k\bigr)=e^{2\pi\mathrm i\alpha}z^\alpha(\log z+2\pi\mathrm i)^k,\qquad \alpha\in\C,\ k\in\N .
\]
The operator $\mathcal M$ fixes polynomials in $z$ and commutes with multiplication by integral powers of $z$. By Definition~\ref{def:matrix-coefficient}, $\mathcal M$ transforms $z^{-2L^h(0)}$ into $z^{-2L^h(0)}e^{-4\pi\mathrm iL^h(0)}$; since $e^{zL^h(1)}$ and $Y(\cdot,z^{-1})$ involve only integral powers of $z$, it follows that
\[
 \mathcal M\,\Theta(v,w;z)=\Theta\bigl(e^{-4\pi\mathrm iL^h(0)}v,w;z\bigr),\qquad v,w\in V.
\]
Note that $L(0)$ acts on $V_n$ as $n\id_{V_n}$ and commutes with $h_0$, so $e^{-4\pi\mathrm iL^h(0)}=e^{4\pi\mathrm ih_0}$. On the other hand, $\Theta(v,w;z)$ is a polynomial by Lemma~\ref{lem:ode}~(3) and is therefore fixed by $\mathcal M$; comparing this with the above identity, we obtain
\begin{equation}\label{eq:theta-vanish}
 \Theta\bigl((e^{4\pi\mathrm ih_0}-\id_V)v,w;z\bigr)=0,\qquad v,w\in V.
\end{equation}
Suppose that $e^{4\pi\mathrm ih_0}\ne\id_V$. Let $m\in\Z$ be the smallest integer such that $(e^{4\pi\mathrm ih_0}-\id_V)V_m\ne0$, and choose an eigenvector $y\ne0$ of $h_0$ in the $h_0$-stable finite-dimensional subspace $(e^{4\pi\mathrm ih_0}-\id_V)V_m$, say $h_0y=qy$ with $q\in\C$.
By Lemma~\ref{lem:relations}~(2), we have $[h_0,L^h(1)]=0$, so $L^h(1)$ commutes with $e^{4\pi\mathrm ih_0}-\id_V$; since $L^h(1)V_m\subseteq V_{m-1}$ by Lemma~\ref{lem:relations}~(3), we obtain $L^h(1)y\in(e^{4\pi\mathrm ih_0}-\id_V)V_{m-1}=0$ by the minimality of $m$.
Applying Lemma~\ref{lem:nonvanishing} to $y$, we find $j\in\Z$ and $w\in V_j$ such that $\langle\one',Y(y,z)w\rangle\ne0$; by \eqref{eq:coefficient}, $\langle\one',y_{m+j-1}w\rangle\ne0$, and hence $\Theta(y,w;z)\ne0$ by \eqref{eq:monomial}. This contradicts \eqref{eq:theta-vanish}, since $y=(e^{4\pi\mathrm ih_0}-\id_V)v$ for some $v\in V_m$.
Therefore $e^{4\pi\mathrm ih_0}=\id_V$. Considering the Jordan decomposition of $h_0$ on each finite-dimensional $V_n$, we conclude that $h_0$ is diagonalizable with eigenvalues in $\frac12\Z$.

\smallskip\noindent
Next, we prove that $n-2q\ge1$. Let $n\in\Z_{>0}$, $q\in\frac12\Z$, and $0\ne v\in V_n$ with $h_0v=qv$. Let $k\in\N$ be the largest integer such that $L^h(1)^kv\ne0$, and set $y=L^h(1)^kv$ and $m=n-k$.
Lemma~\ref{lem:relations}~(3) shows that $y\in V_m$; since $n\ge1$ and $L^h(1)V_1=0$, we also have $m\ge1$. Moreover, $L^h(1)y=0$ and $h_0y=qy$ by the choice of $k$ and by Lemma~\ref{lem:relations}~(2), respectively.
As before, Lemma~\ref{lem:nonvanishing} and \eqref{eq:coefficient} give $j\in\Z$ and $w\in V_j$ such that $\langle\one',y_{m+j-1}w\rangle\ne0$.
Since $V$ is of CFT type, $j\ge0$. If $j=0$, then $w\in\C\one$, and $y_{m-1}\one=0$ by Definition~\ref{def:voa}~(2) and $m\ge1$; this contradicts $\langle\one',y_{m+j-1}w\rangle\ne0$. Hence $j\ge1$.
By Lemma~\ref{lem:relations}~(3), we have $L^h(1)^{j-1}w\in V_1$, and hence $L^h(1)^jw=0$; together with \eqref{eq:ode}, this gives $\frac{d^j}{dz^j}\Theta(y,w;z)=0$.
By \eqref{eq:monomial}, $\Theta(y,w;z)$ is a nonzero multiple of $z^{j-m+2q}$, and its $j$th derivative vanishes if and only if $j-m+2q\in\{0,\ldots,j-1\}$. Thus $m-2q\ge1$, and so $n-2q=(m-2q)+k\ge1$.

\smallskip\noindent
(2) By (1), $h_0$ is diagonalizable on each $V_n$, so $L^h(0)=L(0)-h_0$ is also diagonalizable, and every eigenvector of $h_0$ in $V_n$ with eigenvalue $q$ is an eigenvector of $L^h(0)$ with eigenvalue $n-q$. If $n\in\Z_{>0}$, then (1) gives
\[
 n-q=\frac{n+(n-2q)}{2}\ge\frac{n+1}{2}\ge1,
\]
and $n-q=1$ if and only if $n=1$ and $q=0$; if $n=0$, then $V_0=\C\one$, and since $h_0\one=0$ by Lemma~\ref{lem:relations}~(1), we get $L^h(0)\one=0$, that is, $L^h(0)$ vanishes on $V_0$.
Consequently, the eigenvalues of $L^h(0)$ lie in $\frac12\N$, $\ker L^h(0)=\C\one$, $\ker(L^h(0)-\id_V)=V_1\cap\ker h_0$, and the eigenspace of $L^h(0)$ with eigenvalue $\mu\in\frac12\N$ is contained in $\bigoplus_{0\le n\le2\mu}V_n$ and is therefore finite-dimensional.
As for the action of $L^h(1)$ on $\ker(L^h(0)-\id_V)$, Lemma~\ref{lem:relations}~(3) gives $L^h(1)\ker(L^h(0)-\id_V)\subseteq L^h(1)V_1=0$.

\smallskip\noindent
(3) By Lemma~\ref{lem:relations}~(1), $h_0$ is a derivation of $(V,\omega)$, and it preserves each finite-dimensional $V_n$; hence $\sigma_h=e^{2\pi\mathrm ih_0}\in\Aut(V,\omega)$, and $\sigma_h^2=e^{4\pi\mathrm ih_0}=\id_V$ by (1).
Again by (1), $V$ is the direct sum of the eigenspaces of $h_0$, with eigenvalues in $\frac12\Z$, and $\sigma_h$ acts on the eigenspace with eigenvalue $q$ as the scalar $e^{2\pi\mathrm iq}=\pm1$; hence $V^{\sigma_h}$ is the sum of the eigenspaces of $h_0$ with integral eigenvalues. Since $h_0h=0$ by Lemma~\ref{lem:relations}~(1), we have $h\in V^{\sigma_h}$; moreover, $\sigma_h$ fixes $\omega$ and commutes with $L(-1)$, so $\omega^h=\omega+L(-1)h\in V^{\sigma_h}$.
By the discussion following \eqref{eq:shift}, $\omega^h$ satisfies, on the vertex subalgebra $V^{\sigma_h}$, all the conditions of Definition~\ref{def:conformal-vector} except the one concerning $L^h(0)$. By (2) and the above description of $V^{\sigma_h}$, the operator $L^h(0)$ is diagonalizable on $V^{\sigma_h}$ with nonnegative integral eigenvalues and finite-dimensional eigenspaces, and its eigenspace with eigenvalue zero is $\C\one$.
Thus $\omega^h$ is a conformal vector of $V^{\sigma_h}$, and Remark~\ref{rem:cv-voa}~(2) shows that $(V^{\sigma_h},Y,\one,\omega^h)$ is a vertex operator algebra of CFT type whose subspace of conformal weight one is $\ker(L^h(0)-\id_V)=V_1\cap\ker h_0$, which, by (2), is annihilated by $L^h(1)$.
Taking the finite group $G=\langle\sigma_h\rangle$ in Proposition~\ref{prop:dlm}, we see that $V^{\sigma_h}$ is simple; since simplicity does not depend on the conformal vector, Proposition~\ref{prop:selfdual} shows that $(V^{\sigma_h},\omega^h)$ is self-contragredient.

\smallskip\noindent
(4) Let $G$ be a subgroup of $\Aut(V,\omega)$ with $h\in(V_1)^G$. For $g\in G$, we have $gh_0g^{-1}=(gh)_0=h_0$, so $g\sigma_h=\sigma_hg$; moreover, $g$ fixes $\omega$ and commutes with $L(-1)$, so $g\omega^h=\omega+L(-1)(gh)=\omega^h$.
\end{proof}

In the regular case, the following corollary follows immediately from Theorem~\ref{thm:weightone}~(3), Proposition~\ref{prop:mcrae}, and Lemma~\ref{lem:relations}~(1).

\begin{corollary}\label{cor:evenfixed}
Let $(V,Y,\one,\omega)$ be a simple regular vertex operator algebra of CFT type, and let $h\in\Sol(V)$, with $\sigma_h=e^{2\pi\mathrm ih_0}$.
Then $(V^{\sigma_h},Y,\one,\omega^h)$ is strongly rational.
\end{corollary}

\section{Proof of Theorem~\ref{thm:main}}\label{sec:proofs}
In this section, we prove Theorem~\ref{thm:main}.
We first establish Lemma~\ref{lem:square} and then prove the two directions of the theorem; finally, we deduce Corollary~\ref{cor:regular-down} from the forward direction and use Example~\ref{ex:shifted} to show that this corollary applies to vertex operator algebras that are not self-contragredient.

Given a finite subgroup $G$ of $\Aut(V,\omega)$ and a solution $h\in(V_1)^G$ of the conformal weight one equation, the following lemma describes the common fixed points of $G$ and $\sigma_h$.

\begin{lemma}\label{lem:square}
Let $(V,Y,\one,\omega)$ be a simple vertex operator algebra of CFT type, let $G$ be a finite subgroup of $\Aut(V,\omega)$, let $h\in\Sol(V)\cap(V_1)^G$, and set $\sigma_h=e^{2\pi\mathrm ih_0}$. Then $G$ fixes $\omega^h$ and preserves $V^{\sigma_h}$, so that $G|_{V^{\sigma_h}}=\{g|_{V^{\sigma_h}}:g\in G\}$ is a finite subgroup of $\Aut(V^{\sigma_h},\omega^h)$ whose fixed-point subalgebra is $(V^{\sigma_h})^G=V^{\sigma_h}\cap V^G$. Moreover, $\sigma_h$ preserves $V^G$, $\sigma_h|_{V^G}\in\Aut(V^G,\omega)$, and the fixed-point subalgebra of $\sigma_h|_{V^G}$ is $(V^G)^{\sigma_h}=(V^{\sigma_h})^G$.
\end{lemma}
\begin{proof}
By Theorem~\ref{thm:weightone}~(4), $G$ fixes $\omega^h$, and $\sigma_h$ commutes with every element of $G$; hence $G$ preserves $V^{\sigma_h}$, and $\sigma_h$ preserves $V^G$. For $g\in G$, the restriction $g|_{V^{\sigma_h}}$ is a linear isomorphism of $V^{\sigma_h}$ with inverse $g^{-1}|_{V^{\sigma_h}}$; it fixes $\one$ and $\omega^h$ and, like $g$, satisfies $g(a_nb)=(ga)_n(gb)$ for all $a,b\in V^{\sigma_h}$ and $n\in\Z$. Since $(V^{\sigma_h},Y,\one,\omega^h)$ is a vertex operator algebra by Theorem~\ref{thm:weightone}~(3), it follows that $g|_{V^{\sigma_h}}\in\Aut(V^{\sigma_h},\omega^h)$. Thus $G|_{V^{\sigma_h}}$ is a finite subgroup of $\Aut(V^{\sigma_h},\omega^h)$, and its fixed-point subalgebra is $(V^{\sigma_h})^G=V^{\sigma_h}\cap V^G$. Similarly, Theorem~\ref{thm:weightone}~(3) gives $\sigma_h\in\Aut(V,\omega)$; as $\sigma_h$ preserves $V^G$, we have $\sigma_h|_{V^G}\in\Aut(V^G,\omega)$, and its fixed-point subalgebra is $(V^G)^{\sigma_h}=V^G\cap V^{\sigma_h}=(V^{\sigma_h})^G$.
\end{proof}

We now prove Theorem~\ref{thm:main}.

\begin{proof}[Proof of Theorem~\ref{thm:main}]
Let $(V,Y,\one,\omega)$ be a simple vertex operator algebra of CFT type, and let $G$ be a finite subgroup of $\Aut(V,\omega)$. By the discussion in Section~\ref{subsec:voa} and Proposition~\ref{prop:dlm}, $(V^G,Y,\one,\omega)$ is a simple vertex operator algebra of CFT type.

\smallskip\noindent
(1) Suppose that $(V,\omega)$ is regular. By Proposition~\ref{prop:existence} and Lemma~\ref{lem:average}~(1), we may choose $h\in\Sol(V)\cap(V_1)^G$. Applying Corollary~\ref{cor:evenfixed} to $V$, we see that $(V^{\sigma_h},\omega^h)$ is strongly rational.
Lemma~\ref{lem:square} shows that $G|_{V^{\sigma_h}}$ is a finite subgroup of $\Aut(V^{\sigma_h},\omega^h)$ with fixed-point subalgebra $(V^{\sigma_h})^G$; hence Proposition~\ref{prop:orbifold}~(1) implies that $((V^{\sigma_h})^G,\omega^h)$ is strongly rational, and therefore regular by Proposition~\ref{prop:c2}~(1).
By Lemma~\ref{lem:square} and Theorem~\ref{thm:weightone}~(3), $\sigma_h|_{V^G}$ generates a cyclic subgroup of $\Aut(V^G,\omega)$ of order at most $2$, and the fixed-point subalgebra of this subgroup is $(V^G)^{\sigma_h}=(V^{\sigma_h})^G$. Hence $\omega$ also makes $(V^{\sigma_h})^G$ a vertex operator algebra, and Proposition~\ref{prop:c2}~(2) shows that $((V^{\sigma_h})^G,\omega)$ is regular as well.
Finally, since $V^G$ is simple, Lemma~\ref{lem:solvable-up}~(2) implies that $(V^G,\omega)$ is regular.

\smallskip\noindent
(2) Suppose that $(V^G,\omega)$ is regular. Applying Proposition~\ref{prop:existence} to the simple regular vertex operator algebra $(V^G,\omega)$ of CFT type, we may choose $h\in\Sol(V^G)$; by Lemma~\ref{lem:average}~(2), we have $h\in\Sol(V)\cap(V_1)^G$.
Note that the vertex operator of $V^G$ is the restriction of $Y$, so applying Definition~\ref{def:shift} and Theorem~\ref{thm:weightone} to $h$ in $V^G$ yields $\omega^h$ and $\sigma_h|_{V^G}$. Hence, by Corollary~\ref{cor:evenfixed} applied to $V^G$, $((V^G)^{\sigma_h},\omega^h)$ is strongly rational.
On the other hand, applying Theorem~\ref{thm:weightone}~(3) to $V$, we see that $(V^{\sigma_h},\omega^h)$ is a simple vertex operator algebra of CFT type; this step does not use the regularity of $V$.
By Lemma~\ref{lem:square}, $G|_{V^{\sigma_h}}$ is a finite subgroup of $\Aut(V^{\sigma_h},\omega^h)$ with fixed-point subalgebra $(V^{\sigma_h})^G=(V^G)^{\sigma_h}$; therefore Proposition~\ref{prop:orbifold}~(2) implies that $(V^{\sigma_h},\omega^h)$ is strongly rational, and hence regular by Proposition~\ref{prop:c2}~(1).
Since $\omega$ also makes $V^{\sigma_h}$ a vertex operator algebra, Proposition~\ref{prop:c2}~(2) shows that $(V^{\sigma_h},\omega)$ is regular as well.
Finally, by Theorem~\ref{thm:weightone}~(3), $\sigma_h$ generates a cyclic subgroup of $\Aut(V,\omega)$ of order at most $2$; since $V$ is simple, Lemma~\ref{lem:solvable-up}~(2) implies that $(V,\omega)$ is regular.
\end{proof}

By Proposition~\ref{prop:c2}~(1) and Lemma~\ref{lem:simple}, a regular vertex operator algebra of CFT type is simple; hence the forward direction of Theorem~\ref{thm:main} yields the following corollary.

\begin{corollary}\label{cor:regular-down}
Let $(V,Y,\one,\omega)$ be a regular vertex operator algebra of CFT type, and let $G$ be a finite subgroup of $\Aut(V,\omega)$. Then $(V^G,Y,\one,\omega)$ is regular.
\end{corollary}

We conclude by returning to Example~\ref{ex:shifted}.

\begin{remark}\label{rem:shifted-orbifold}
The vertex operator algebra $(V_L,\omega_L+\eta(-2)\one)$ of Example~\ref{ex:shifted} is not self-contragredient, so \cite[Corollary~5.25]{CM} and \cite[Theorem~1.4]{Riesen} cannot be applied to it directly. However, it is a regular vertex operator algebra of CFT type, and Corollary~\ref{cor:regular-down} shows that, for every finite subgroup $G$ of $\Aut(V_L,\omega_L+\eta(-2)\one)$, the fixed-point subalgebra $(V_L^G,\omega_L+\eta(-2)\one)$ is regular.
\end{remark}

\end{document}